\documentclass[12pt,twoside,a4paper]{article}

\usepackage{tikz}
\usepackage{graphicx}
\usepackage[cp1251]{inputenc}
\usepackage{listings}
\usepackage[english, russian]{babel}
\usepackage{amsmath, amssymb, amsthm}
\usepackage{amsfonts}
\usepackage{cite}
\usepackage{srcltx}

\newtheorem{lemma}{Lemma}

\usepackage[left=2cm, right=2cm, top=2cm, bottom=2cm]{geometry}

\begin{document}
\renewcommand{\proofname}{Proof}
	
\title{ON CHARACTERIZATION OF FINITE SIMPLE GROUPS BY ORDER AND GRUENBERG--KEGEL GRAPH}
\author{K.\,A.\,Kovalchuk (Ilenko)}
\date{}

\maketitle
\bigskip

\begin{center}
	\textbf{Abstract}
\end{center}
\begin{quote}
	\small
	Let $G$ be a finite group. The spectrum $\omega(G)$ is the set of all element orders of $G$. A graph $\Gamma(G)$ whose vertex set is the set $\pi(G)$ of all prime divisors of $|G|$ and in which two distinct vertices $p$ and $q$ are adjacent if and only if $pq \in \omega(G)$ is called the Gruenberg-Kegel graph (or the prime graph) of $G$. Denote the number of connected components of $\Gamma(G)$ by $s(G)$. In 2009, A.~V.~Vasil'ev, M.~A.~Grechkoseeva, and V.~D.~Mazurov proved that each finite simple group $S$ is uniquely determined by $|S|$ and $\omega(S)$. If $q$ is odd and $n\ge 3$, then $|PSp_{2n}(q)|=|P\Omega_{2n+1}(q)|$ and $\Gamma(PSp_{2n}(q))=\Gamma(P\Omega_{2n+1}(q))$. In this paper, we prove that if $L$ is a finite simple group with $s(L) \ge 3$ and $H$ is a finite group with $|H|=|L|$ and $\Gamma(H)=\Gamma(L)$, then $H\cong L$.

	
	Пусть $G$ -- конечная группа. Спектром $\omega(G)$ будем называть множество всех порядков элементов группы $G$. Граф $\Gamma(G)$, множество вершин которого совпадает с множеством $\pi(G)$ всех делителей $|G|$ и в котором две вершины $p$ и $q$ смежны тогда и только тогда когда $pq \in \omega(G)$, называется графом Грюнберга--Кегеля или графом простых чисел группы $G$. Обозначим число компонент связности $\Gamma(G)$ через $s(G)$. В 2009 г. А.~В.~Васильевым, М.~А.~Гречкосеевой и В.~Д.~Мазуровым было доказано, что каждая конечная простая группа $S$ единственным образом определяется по своему порядку $|S|$ и спектру $\omega(S)$. Если $q$ нечетно и $n\ge 3$, то $|PSp_{2n}(q)|=|P\Omega_{2n+1}(q)|$ и $\Gamma(PSp_{2n}(q))=\Gamma(P\Omega_{2n+1}(q))$. В этой работе мы докажем, что если $L$ -- конечная простая группа такая, что $s(L) \ge 3$, и $H$ -- конечная группа такая, что $|H|=|L|$ и $\Gamma(H)=\Gamma(L)$, то $H\cong L$.
	
	Ключевые слова: конечная группа, простая группа, граф Грюнберга--Кегеля (граф простых чисел), распознаваемость по порядку и графу Грюнберга--Кегеля.

\end{quote}

\begin{flushright}
	Dedicated to the bright memory of my grandmother,\
	Nadezhda~A.~Ilenko
\end{flushright}

\section{Introduction}

Throughout the paper the term ``group'' means a ``finite group'' and the term ``graph'' means an ``undirected graph without loops and multiple edges''.

Let $G$ be a group. The spectrum $\omega(G)$ is the set of all element orders of $G$. A graph $\Gamma(G)$ whose vertex set is the set $\pi(G)$ of all prime divisors of $|G|$ and in which two distinct vertices $p$ and $q$ are adjacent if and only if $pq \in \omega(G)$ is called the Gruenberg-Kegel graph (or the prime graph) of $G$. Denote by $s(G)$ the number of connected components of $\Gamma(G)$.

W. Shi posed the problem \cite[Problem~12.39]{Kourovka} of characterization of finite simple group by its spectrum and order. This question was investigated in a series of papers, and in 2009 by A.V. Vasil'ev, M.A. Grechkoseeva and V.D. Mazurov~\cite{VGM}, proved that if $G$ is a finite simple group and $H$ is a finite group such that $\omega(H)=\omega(G)$ and $|H|=|G|$, then $H \cong G$. The concept of Gruenberg--Kegel graph widely generalizes the concept of spectrum of a finite group, hence, the problem of characterization of a finite simple group by its order and Gruenberg--Kegel graph naturally arises. In the general case, the problem has a negative solution since if $q$ is odd and $n\ge 3$, then $|PSp_{2n}(q)|=|P\Omega_{2n+1}(q)|$ and $\Gamma(PSp_{2n}(q))=\Gamma(P\Omega_{2n+1}(q))$. However, the situation is distinct in the case then Gruenberg--Kegel graph of a finite simple group has at least $3$ connected components.

\medskip

We prove the following theorem.

\medskip

{\bf MAIN THEOREM.} {\it If $L$ is a simple group with $s(L) \ge 3$ and $H$ is a finite group with $|H|=|L|$ and $\Gamma(H)=\Gamma(L)$, then $H\cong L$. }

\medskip

A nonabelian simple group $S$ is called \begin{itemize}
	\item {\it recognizable} by Gruenberg--Kegel graph if for each group $H$ the equality $\Gamma(H) = \Gamma(S)$ implies $H \cong S${\rm;}
	
	\item {\it quasirecognizable} by Gruenberg--Kegel graph if any group $H$ with $\Gamma(H) = \Gamma(S)$ has a unique nonabelian composition factor $L$ and $L\cong S$.
\end{itemize} 

It is clear that if a simple group $S$ is quasirecognizable by Gruenberg--Kegel graph, then $S$ is uniquelly determined by its order and Gruenberg--Kegel graph. 

\smallskip

A crucial step in the proof of MAIN THEOREM is the following theorem. 

\medskip

{\bf Theorem~1.} {\it Let $L\cong PSL_2(p)$, where $p$ is a prime with $13\le p \equiv 1\pmod{4}$. Then the following statements hold{\rm:}
	
	$(1)$ if $p>13$, then $L$ is quasirecognizable by Gruenberg--Kegel graph{\rm;}
	
$(2)$ if $p=13$ and $H$ is a group with $\Gamma(H)=\Gamma(L)$, then $H$ has a unique nonabelian compositional factor $S$ and $S \in \{PSL_2(13),G_2(3)\}$.
} 

\medskip

Statement~$(1)$ of Theorem~$1$ was obtained in~\cite[Theorem~3.2]{Khosravi}. This work was one of the first to investigate the question of whether a group can be characterized by  Gruenberg--Kegel graph, but unfortunately, in~\cite{Khosravi} the authors do not provide a complete proof of Theorem~3.2 and claim that the proof in many cases is analogous to the proof of Theorem~3.1 in which the case $p\equiv 3 \pmod{4}$ was investigated. However, in both cases $p\equiv 3 \pmod{4}$ and $p\equiv 1\pmod{4}$, the investigation boil down to solving different Diophantine equations, and the second case turns out to be much more complicated, and an important part of proof was missed in~\cite{Khosravi}, in particular, by this reason they missed the equality $\Gamma(PSL_2(13))=\Gamma(G_2(3))$. In this paper we provide a complete proof of Theorem~$1$.

\section{Preliminaries}

We use the notation $(m, n)$ for the greatest common divisor of integers $m$ and $n$. For a natural $n$, denote by $\pi(n)$ the set of prime divisors of $n$. If $n$ is a nonzero integer and $r$ is an odd prime, then $n_r$ denotes the {\it $r$-part} of $n$ (i.\,e. the largest power of $r$ which divides $n$), and if  $n_r = 1$, then $e(r, n)$ denotes the multiplicative order of $n$ modulo $r$. Fix an integer $q$ with $|q| > 1$. A prime $r$ is said to be a primitive prime divisor of $q^i - 1$ if $e(r, q) = i$. We write $r_i(q)$ to denote some primitive prime divisor of $q^i - 1$, if such a prime exists, and $R_i(q)$ to denote the set of all such divisors.  Note that for all $i, j$ such that $i \ne j$, $R_i(q) \cap R_j(q) = \emptyset$ holds.\\

\begin{lemma}
	\label{Zhigmondy} 
	{\rm(}A corollary to Zsigmondy's theorem, {\rm \cite{Zhigmondy}}{\rm)} Let $q$ be an integer greater than $1$. For every positive integer $m$ there exists a prime $r$ with $e(r, q) = m$ except in the cases $q = 2$ and $m = 1$, $q = 3$ and $m = 1$, and $q = 2$ and $m = 6$. In other words, with the exceptions mentioned above, $R_m(q) \ne \emptyset$.
\end{lemma}

\begin{lemma}
	\label{Gerono}
	{\rm(}Gerono Theorem, {\rm \cite{Gerono})} Let $p$ and $q$ be primes such that $p^a - q^b = 1$ for some integer numbers $a \ge 0$ and $b \ge 0$. Then $(p^a, q^b) \in {(3^2, 2^3), (2^a, q), (p, 2^b)}$, where $a$ is a prime and $b$ is a power of $2$.\\
\end{lemma}

\begin{lemma}
	{\rm(}{\rm \cite[Lemma~6]{GL}}{\rm)}\label{GL1} Let $q, m$, and $k$ be positive integers. Then $R_{mk}(q) \subseteq R_m(q^k)$. If, in addition, $(m, k) = 1$, then $R_m(q) \subset R_m(q^k)$.
\end{lemma}

The next lemma is a consequence of Fermat’s little theorem. 
	
\begin{lemma}\label{DND}
	If $r \in R_i(q)$, then $r = ik + 1$, where $k$ is a positive integer.	
\end{lemma}

The following assertion is easy-proving.

\begin{lemma}\label{Nonsquares} Let $q>1$ be an odd number. Then the following numbers{\rm:}
	\begin{itemize}
		
		\item[$(a)$] $\frac{q^{10}+q^5+1}{q^2+q+1} = q^8-q^7+q^5-q^4+q^3-q+1${\rm;} 
		
		\item[$(b)$] $\frac{q^10-q^5+1}{q^2-q+1} = q^8+q^7-q^5-q^4-q^3+q+1${\rm;}
		
		\item[$(c)$] $\frac{q^{10}+1}{q^2+1} = q^8-q^6+q^4-q^2+1${\rm;} 
		
	\end{itemize}
are non-squares.
\end{lemma}

\begin{proof} We can check directly that Lemma holds if $q\le 11$. Thus, assume that $q > 11$. 
	
$(a)$ Let $F(q) = q^8-q^7+q^5-q^4+q^3-q+1$ and and $A(q) = 16q^4-8q^3-2q^2+7q-5$. Then the following equalities hold{\rm:}
$$256P(q) - A(q)^2 = 12q^4+204q^3-69q^2-186q+231 = 12q^4+q(204q^2-69q-186)+2310,$$
$$(A(q)+1)^2-256P(q) = 20q^4-220q^3+65q^2+200q-240=20q^3(q-11)+5(13q^2+40q-48).$$
It is clear that if $q > 11$, then $A(q)^2 < 256P(q) < (A(q)+1)^2.$ This is a contradiction.

\smallskip

$(b)$ Let $F(q) = q^8+q^7-q^5-q^4-q^3+q+1$. Set $P(q) = 16x^4 + 8x^3 - 2x^2 - 7x - 5$. Then the following equalities hold{\rm:} $$256F(q) - (P(q)-1)^2 = 44q^4 - 188q^3- 73q^2 + 172q+ 220;$$  $$(P(q) + 1)^2 - 256F(q) = 20q^4 + 220q^3 + 65q^2 - 200q - 240.$$
It is clear that if $q > 11$, then $(P(q)-1)^2<256F(q)<(P(q) + 1)^2.$ Thus, if $F(q)$ is a square, then $$0=256F(q)-(P(q))^2=3(4q^4 - 68q^3 - 23q^2 + 62q+ 77).$$ Considering the three possible residues of $q$ modulo $3$, in each case we conclude that $4q^4 - 68q^3 - 23q^2 + 62q+ 77 \not \equiv 0 \pmod{3}.$ This is a contradiction. 

$(c)$ Let $F(q) = q^8 - q^6 + q^4 - q^2 + 1$ and $A(q) = 2q^4-q^2 = q^2(2q^2 - 1)$. We have 
$$4F(q) - A^2 = 3q^4-4q^2+4=3(q^2-1)^2+2q^2+1>0;$$
$$(A+1)^2-4F(q) = q^4+2q^2-3=(q^2-1)( q^2+3) > 0.$$
Thus, $A^2<4F(q)<(A+1)^2.$ This is a contradiction.

\end{proof}

\medskip

Denote by $\{\pi_i(G) | 1 \le i \le s(G)\}$ the set of connected components of $\Gamma(G)$ (if $|G|$ is even, then we assume that $2 \in \pi_1(G)$).\\

\begin{lemma}
	\label{MPS}
	{\rm \cite[Lemma 2.16]{MPS}}: Let $G$ be a group with a nontrivial nilpotent normal subgroup $K$ such that $G/K$ has a subgroup $H$ isomorphic to $E_8(q)$, where $q$ is a prime power. Then $R_{24}(q) \subset \pi_1(G)$.
\end{lemma}

We will denote by $F(G)$ the Fitting subgroup of $G$ (i. e. the largest nilpotent normal subgroup of $G$), by $Soc(G)$ the socle of $G$ (i. e. the subgroup of $G$ generated by the set of all non-trivial minimal normal subgroups of $G$), by  $\Phi(G)$ the Frattini subgroup of $G$ (i.e. the intersection of all maximal subgroups of $G$) and by $O_p(G)$ the largest normal $\pi$-subgroup of $G$, and if $\pi = \{p\}$, then we write $O_p(G)$ instead of $O_{\{p\}}(G)$. Note that $\Phi(G) \le F(G)$ and $\Phi(G)$ is characteristic subgroup of $G$. A clique is a subset of vertices of an undirected graph such that every two distinct vertices in the subset are adjacent.

A finite group $G$ is called a Frobenius group if it contains a proper non-trivial subgroup $H$ (called the Frobenius complement) such that \(H \cap H^g = 1\) for every \(g \in G \setminus H\). The Frobenius Kernel of $G$ is the set \(K = \left(G \setminus \bigcup_{g \in G} H^g\right) \cup \{1\}\). By Thompson's and Frobenius' theorems, $K$ is a nilpotent normal subgroup of $G$, and \(G = K \rtimes H\).

\begin{lemma}
	\label{GKTheorem}
	{\rm (}Gruenberg--Kegel Theorem, {\rm see \cite[Theorem~A]{JWilliams}, \cite[Lemma~3]{mazxucao}, and \cite[Lemma~5]{maz})} If~$G$ is a group with disconnected Gruenberg--Kegel graph, then one of the following statements holds{\rm:}
	\begin{itemize}
		\item[$(1)$] $G$ is a Frobenius group, $s(G)=2$, $G=KC$, where $K$ is the Frobenius kernel of $G$ and $C$ is a Frobenius complement of $G$, and connected components of $\Gamma(G)$ are $\pi(K)$ and $\pi(C)$; moreover, $K$ is nilpotent, therefore, $\Gamma(K)$ is a clique, and if $G$ is solvable, then $\Gamma(C)$ is a clique and if $G$ is non-solvable, then $\Gamma(C)$ contain vertices $2$, $3$ and $5$ and is a clique without edge $\{3,5\}${\rm;}
		\item[$(2)$] $G$ is a $2$-Frobenius group, $s(G)=2$, $G = ABC$, where $A$ and $AB$ are normal subgroups of  $G$, $B$ is normal in $BC$,  and  $AB$ and $BC$ are Frobenius groups with kernels $A$ and $B$, respectively; connected components of $\Gamma(G)$ are  $\pi(A) \cup \pi(C)$ and $\pi(B)$, both are cliques{\rm;}
		\item[$(3)$] $G$ is an extension of a nilpotent $\pi_1(G)$-group by a group~$A$, where $S \unlhd A\le Aut(S)$,~$S$ is a simple non-abelian group with $s(G)\le s(S)$, and $A/S$ is a $\pi_1(G)$-group.
	\end{itemize}
\end{lemma}

Let $S$ be a finite simple group of Lie type in characteristic $p$. Let $A$ be any abelian $p$-group with an $S$-action. An element $s\in S$ is said to be unisingular on $A$ if $s$ has a (nonzero) fixed point on $A$. The group $S$ is said to be unisingular if every element $s \in S$ acts unisingularly on every finite abelian $p$-group $A$ with an $S$-action. Denote by $PSL^{\epsilon}_n(q)$, where $\epsilon \in \{+, -\}$, the group $PSL_n(q)$ if $\epsilon = 1$ and $PSU_n(q)$ if $\epsilon = -1$. Similarly, $E^{\epsilon}_6(q)$ denotes the simple group $E_6(q)$ if $\epsilon = 1$ and $^2E_6(q)$ if $\epsilon = -1$.
\begin{lemma}\label{ConGraph}
{\rm(}{\rm \cite[Theorem~1.3]{GT}}{\rm)} A finite simple group $S$ of Lie type of characteristic $p$ is unisingular if and only if $S$ is one of the following:

$(1)$ $PSL^{\epsilon}_n(p)$ with $\epsilon \in \{+, -\}$ and $n$ divides $p - \epsilon1$;

$(2)$ $P{\Omega}_{2n+1}(p)$, $PSp_{2n}(p)$ with $p$ odd;

$(3)$ $P{\Omega}^{\epsilon}_{2n+1}(p)$ with $\epsilon \in \{+, -\}$, $p$ odd, and $\epsilon = (-1)^{\frac{n(p-1)}{2}}$;

$(4)$ $^2G_2(q)$, $F_4(q)$, $^2F_4(q)$, $E_8(q)$ with $q$ arbitrary;

$(5)$ $G_2(q)$ with $q$ odd;

$(6)$ $E^{\epsilon}_6(p)$ with $\epsilon \in \{+, -\}$ and $3$ divides $p - \epsilon1$;

$(7)$ $E_7(p)$ with $p$ odd.
\end{lemma}

\begin{lemma}\label{SmGrAct}
	{\rm(}{\rm \cite[Theorem~1.1]{TZ}}{\rm)} Let $G$ be one of the groups $^2B_2(q)$, where $q > 2$, $^2G_2(q)$, where $q > 3$, $^2F_4(q)$, $G_2(q)$, $^3D_4(q)$. Let $g \in G$ be an element of prime power order coprime to $q$. Let $\phi$ be a nontrivial irreducible representation of $G$ over a field $F$ of characteristic $l$ coprime to $q$. Then the minimum polynomial degree of $\phi(g)$ equals $|g|$, unless possibly when $G = ^2F_4(8)$, $l = 3, p = 109$ and $\phi(1) < 64692$.
\end{lemma}	
	
\begin{lemma}[{\rm (\cite[Lemma~4]{Dolfi_co})}]\label{Brauer} Let $G$ be a finite simple group, $F$ be a field of characteristic $p > 0$, $V$ be an absolute irreducible $GF$-module, and $\beta$ be a Brauer character of $V$. If $g \in G$ is an element of prime order distinct from $p$, then
	$$
	dim C_V (g) = (\beta_{\langle g \rangle}, 1_{\langle g \rangle}) = \frac{1}{|g|}\sum_{x \in {\langle g \rangle}} \beta(x).
	$$
\end{lemma}

\section{Proof of Theorem~1}  

Let $L=PSL_2(p)$, where $p$ is a prime with $13<p\equiv 1 \pmod{4}$ and $H$ be a group with $\Gamma(H)=\Gamma(L)$. By~\cite{VasVdov05,VasVdov11}, $\Gamma(L)$ is a union of $3$ cliques{\rm:}
$$\pi_1(L)=\pi(p-1), \mbox{  }\mbox{  }\mbox{  } \pi_2(L) = \{p\}, \mbox{ } \mbox{ and } \mbox{  } \pi_3(L)=\pi(\frac{p+1}{2}).$$ 

Let $K=F(H)$ and $S=\rm{Soc}(H/K)$. By Lemma~\ref{GKTheorem}, $S$ is simple with $s(S)\ge s(L)=3$. 

We claim that $S \cong L$. We will consider the possibilities for $S$ case by case. Connected components of Gruenberg--Kegel graphs of finite simple groups can be found, for example, in~\cite{AleksKondr}. Note that there are $i>1$ and $j>1$ such that $p_2(L)=\pi_i(S)$ and $\pi_3(L)=\pi_j(S)$.

Let $S\cong A_n$, where both $n$ and $n-2$ are primes. It is clear that if $p=n-2$, then $\frac{p+1}{2}=\frac{n-1}{2}<n$, therefore we have the following system of equations:
\begin{equation}
\begin{cases}
p=n;\\
\pi(\frac{p+1}{2})=\{n-2\}.
\end{cases}
\end{equation}
Thus, $(n-2)=2\cdot (n-2)^s-3$ for some $s$. It is easy to see that $n$ should be at most $5$; a contradiction.

Assume that $S=Lie(q)$ is a group of Lie type, where $q=p_0^a$ and $p_0$ is a prime. 
In this case we have the following system of equations:
\begin{equation}
\begin{cases}
\{p\}=\pi(P(q));\\
\pi(\frac{p+1}{2})=\pi(R(q));
\end{cases}
\end{equation}
where $P(q)$ and $R(q)$ are functions on $q$. Thus, $p^t=P(q)$ for some $t$. Let $r$ be an odd prime divisor of $\frac{p+1}{2}$. Then $r$ divides $R(q)$. 
If $t$ is even, then $p+1$ divides $p^t-1$, therefore, $r$ divides $P(q)-1$, and this implies that $r$ divides $(P(q)-1,R(q))$. 
If $t$ is odd, then $p+1$ divides $p^t+1$, therefore, $r$ divides $P(q)+1$, and this implies that $r$ divides $(P(q)+1,R(q))$. 

\smallskip
 
Let $S\cong PSL_2(q)$. Assume that $q$ is even. Then $\{P(q),R(q)\}=\{q+1,q-1\}$. Let $P(q)=q+1$. If $t$ is even, then $r$ divides $(q,q-1)=1$, which is a contradiction. If $t$ is odd, then $r$ divides $(q+2,q-1)$, therefore, $r=3$. Thus, $q-1=2^a-1=3^s$. By Lemma~\ref{Gerono} we have $q=4$, therefore, $p=5<13$; a contradiction. Let $P(q)=q-1$. If $t$ is odd, then $r$ divides $(q,q+1)=1$; a contradiction. If $t$ is even, then $r$ divides $(q-2,q+1)$, therefore $r=3$. Again, $q+1=2^a+1=3^s$. By Lemma~\ref{Gerono} we have $q=2$ or $q=8$, therefore, $p<13$; a contradiction.  

Assume that $q \equiv 3 \pmod{4}$. Then $\{P(q),R(q)\}=\{q,\frac{q-1}{2}\}$. Let $P(q)=q$. Then $q=p^t \equiv 1 \pmod{4}$; a contradiction. Thus, $P(q)=\frac{q-1}{2}$. If $t$ is even, then $r$ divides $(\frac{q-1}{2}-1,q)=(\frac{q-3}{2},q)$, therefore $r=3$. We have $q=3^a$ for some (odd) $a$, $p=2\cdot 3^b-1$ for some $b$ and $3^a=2\cdot (2\cdot 3^b-1)^t +1$. Since $p>13$, we have $b>1$, $p \equiv -1\pmod{9}$ and $q=3^a \equiv 3 \pmod{9}$. Thus, $q=3$ and therefore $p=1$; a contradiction. If $t$  is odd, then $r$ divides $(\frac{q-1}{2}+1,q)=1$; a contradiction.

Thus, $q \equiv 1 \pmod{4}$. In this case. $\{P(q),R(q)\}=\{q,\frac{q+1}{2}\}$. Let $P(q)=\frac{q+1}{2}$. If $t$ is odd, then $r$ divides $(\frac{q+1}{2}+1,q)=(\frac{q+3}{2},q)$, therefore $r=3$. Again, $q=3^a$, $p=2\cdot 3^b-1>13$ and $3^a=2\cdot (2\cdot 3^b-1)^t -1 \equiv -3 \pmod{9}$; a contradiction.  If $t$ is even, then $r$ divides $(q,\frac{q+1}{2}-1)=(q,q-1)=1$; a contradiction. Thus, $P(q)=q$ and  $p=p_0$. By Lemma~\ref{Zhigmondy}, we have $q=p$, therefore, $S\cong L$.

\medskip

Let $S\cong P\Omega_{2p'}^-(3)$, 
where $p' = 2^n + 1 \ge 3$. If $p' = 3$, then $^2D_3(3) = \Omega_6^-(3) \cong PSU_4(3)$. The Gruenberg--Kegel graph $\Gamma(PSU_4(3))$ consists of three cliques $\{2, 3\}$, $\{5\}$, and $\{7\}$. Since $2 \in \pi(p - 1)$, we have $p \in \{5, 7\}$; a contradiction. Hence, $p' \ge 5$. We have $\{P(3), R(3)\}=\{\frac{3^{2^m+1} + 1}{4}, \frac{3^{2^m}+ 1}{2}\}$. Let $P(3)=\frac{3^{2^m+1} + 1}{4}$. If $t$ is even, then $r$ divides $(\frac{3^{2^m+1} + 1}{4}-1,\frac{3^{2^m}+ 1}{2})=(\frac{3\cdot(3^{2^m} - 1)}{4},\frac{3^{2^m}+ 1}{2})=1$; a contradiction. If $t$ is odd, then $r$ divides $(\frac{3^{2^m+1} + 1}{4}+1,\frac{3^{2^m}+ 1}{2})=(\frac{3^{2^m+1} + 5}{4},\frac{3^{2^m}+ 1}{2})$, therefore, $r$ divides $2\cdot \frac{3^{2^m+1} + 5}{4} - 6 \cdot \frac{3^{2^m}+ 1}{2}=1$; a contradiction. Let $P(3)=\frac{3^{2^m}+ 1}{2}$. If $t$ is even, then $r$ divides $(\frac{3^{2^m}+ 1}{2}-1, \frac{3^{2^m+1} + 1}{4})=(\frac{3^{2^m}-1}{2}, \frac{3^{2^m+1} + 1}{4})$, therefore, $r$ divides $9\cdot \frac{3^{2^m}-1}{2}-2 \cdot \frac{3^{2^m+1} + 1}{4} = -5$. But $3^{2^m+1} + 1\equiv 4 \pmod{5}$; a contradiction. If $t$ is odd, then $r$ divides $(\frac{3^{2^m}+ 1}{2}+1, \frac{3^{2^m+1} + 1}{4})=(\frac{3^{2^m}+3}{2}, \frac{3^{2^m+1} + 1}{4})$, therefore, $r$ divides $6\cdot \frac{3^{2^m}+3}{2}-4 \cdot \frac{3^{2^m+1} + 1}{4} = 8$; a contradiction.

\smallskip

Let $S\cong G_2(q)$, where $q = 3^m$. Then $\{P(q),R(q)\}=\{q^2 - q + 1, q^2 + q + 1\}$. Let $P(q)=q^2 - q + 1$. If $t$ is even, then $r$ divides $(q^2 - q,q^2 + q + 1)$, therefore $r$ divides $(2q-1,q-1)=1$; a contradiction. If $t$ is odd, then $r$ divides $(q^2 - q+2,q^2 + q + 1)=1$; a contradiction. Let $P(q)=q^2 + q + 1$. If $t$ is even, then $r$ divides $(q^2+q,q^2 - q + 1)=1$; a contradiction. If $t$ is odd, then $r$ divides $(q^2+q+2,q^2 - q + 1)$, therefore $r$ divides $7$. Thus, $R_6(q)=\pi(q^2 - q + 1)=\{7\}$. We have $7\in R_6(3)$ and by Lemma~\ref{GL1}, if $q=3^a>3$, then $R_6(q)\setminus \{7\}$ is non-empty. So, $q=3$ and $p=13$. Moreover, it is easy to see that $\Gamma(PSL_2(13))=\Gamma(G_2(3))$.

\smallskip

Let $S\cong F_4(q)$, where $q$ is even. Then $\{P(q),R(q)\}=\{q^4-q^2+1, q^4+1\}$. Let $P(q)=q^4-q^2+1$. If $t$ is even, then $r$ divides $(q^4 - q^2,q^4+1)$, therefore $r$ divides $(q^4+1,q^2-1)=1$; a contradiction.  If $t$ is odd, then $r$ divides $(q^4-q^2+2,q^4+1)=1$, therefore, $r$ divides $(q^4+1,q^2-1)=1$; a contradition. Let $P(q)=q^4+1$. If $t$ is even, then $r$ divides $(q^4,q^4-q^2+1)=1$; a contradiction. If $t$ is odd, then $r$ divides $(q^4+2, q^4-q^2+1)=(q^4+1,q^2+1)=1$; a contradiction. 

\smallskip

Let $S\cong ^2B_2(q)$, where $q=2^{2m+1}>2$. Then $$\{P(q),R(q)\}\subset \{q-1, q^2+\sqrt{(2q)}+1,q^2-\sqrt{(2q)}+1\}.$$ If $P(q)=q-1$, then $p^t=2^{2m+1}-1$ and $t=1$ by Lemma~\ref{Gerono}. Thus, $p \equiv 3 \pmod{4}$; a contradiction. Let $\{P(q),R(q)\}=\{2^{2m+1}+2^{m+1}+1, 2^{2m+1}-2^{m+1}+1\}$ and $P(q)=2^{2m+1}+2^{m+1}+1$. If $t$ is even, then $r$ divides $(2^{2m+1} - 2^{m+1}+1$, $2^{2m+1}+2^{m+1})$; therefore $r=5$. We have $2^{2m+1}-2^{m+1}+1=5^s$ for some $s$. Thus, $5^s-1=2^{m+1}(2^m-1)$ and $2^{m+1}=(5^s-1)_2=4\cdot s_2$. We have $s\ge s_2=2^{m-1}$, therefore $2^{2m+1}-2^{m+1}+1=5^s\ge 5^{2^{m-1}}$. It is clear that the inequality holds only for $m\in \{1,2\}$, therefore, $p \in \{13,41\}$. However, $5\in \pi(PSL_2(13))\setminus \pi(^2B_2(8))$ and $5 \in \pi_1(PSL_2(41))$; a contradiction. If $t$ is odd, then $r$ divides $(2^{2m+1}-2^{m+1}+1,2^{2m+1}+2^{m+1}+2)$, therefore, $r=13$. As above, $2^{m+1}(2^m-1)+1=13^s$ for some $s$ and as above we have $s_2=2^{m-1}$ and $2^{2m+1}-2^{m+1}+1=13^s\ge 13^{2^{m-1}}$. It is clear that this inequality does not hold for each $m \ge 1$. Let $P(q)=2^{2m+1}-2^{m+1}+1$. If $t$ is even, then $r$ divides $(2^{2m+1}-2^{m+1},2^{2m+1}+2^{m+1}+1)$, therefore  $r=5$. We have $2^{2m+1}+2^{m+1}+1 = 5^s$ for some $s$ and as above, we have $s\ge s_2=2^{m-1}$, therefore $2^{2m+1}+2^{m+1}+1=5^s\ge 5^{2^{m-1}}$. It is clear that this inequality holds only for $m \in \{1,2\}$, therefore $p=5$; a contradiction. If $t$ is odd, then $r$ divides $(2^{2m+1}+2^{m+1}+1,2^{2m+1}-2^{m+1}+2)$, therefore $r=13$. As above, we have $2^{2m+1}+2^{m+1}+1 = 13^s$ for some $s$ and $s\ge s_2=2^{m-1}$. We have $2^{2m+1}+2^{m+1}+1=13^s\ge 13^{2^{m-1}}$, and it is clear that the inequality holds only for $m=1$. Then we have $p=5$; a contradiction. Let $P(q)=2^{2m+1}+2^{m+1}+1$ and $R(q)=2^{2m+1}-1$. If $t$ is even, then $r$ divides $(2^{2m+1} - 1$, $2^{2m+1}+2^{m+1})=1$; a contradiction. If $t$ is odd, then $r$ divides $(2^{2m+1}-1,2^{2m+1}+2^{m+1}+2)$, therefore $r=7$ and $2^{2m+1}-7^s=1$. By Lemma~\ref{Gerono}, we have $m=1$ and $p=13$; as above, we obtain a contradiction. Let $P(q)=2^{2m+1}-2^{m+1}+1$ and $R(q)=2^{2m+1}-1$. If $t$ is even, then $r$ divides $(2^{2m+1} - 1$, $2^{2m+1}-2^{m+1})=1$; a contradiction. If $t$ is odd, then $r$ divides $(2^{2m+1}-1,2^{2m+1}-2^{m+1}+2)$, therefore, $r=7$; a contradiction as above.

\smallskip

Let $S\cong E_8(q)$. By Lemma~\ref{MPS}, we have $\{P(q), R(q)\}$ is contained in the following set $$\{q^8-q^7+q^5-q^4+q^3-q+1, q^8+q^7-q^5-q^4-q^3+q+1, q^8-q^6+q^4-q^2+1\}.$$

Let $P(q)=q^8-q^7+q^5-q^4+q^3-q+1$ and $R(q)=q^8+q^7-q^5-q^4-q^3+q+1$. If $t$ is even, then $r$ divides $(q^8+q^7-q^5-q^4-q^3+q+1$, $q^8-q^7+q^5-q^4+q^3-q)$, therefore, $r = 61$. Thus, $q^8+q^7-q^5-q^4-q^3+q+1=61^s$ for some $s$ and $61^s-1=q(q^4-1)(q^3+q^2-1)$, therefore $(61^s-1)_2=q(q^4-1)(q^3+q^2-1)_2$. If $q=2^a$, then $2^a=(61^s-1)_2=4s_2$, therefore, $s_2=q/4$. Thus $q\ge 4$ and $q(q^4-1)(q^3+q^2-1)+1\ge 61^{q/4}$. This inequality does not hold for $q \ge 32$, and for $q\in \{4,8, 16\}$ it is clear that the number $q(q^4-1)(q^3+q^2-1)+1$ is not a power of $61$. Thus, we can assume that $q$ is odd. In this case, $(61^s-1)_2=4s_2=(q^4-1)_2\ge 16$, therefore, $s$ is even which yields a contradiction to Lemma~\ref{Nonsquares}. If $t$ is odd, then $r$ divides $(q^8 + q^7 - q^5 - q^4-q^3+q+1, q^8 - q^7+q^5-q^4+q^3-q+2)$, therefore, $r \in \{47, 5581\}$. By Lemma~\ref{DND}, $r \not = 47$, therefore $r = 5581$. Again, we have $q^8+q^7-q^5-q^4-q^3+q+1=5581^s$ for some $s$ and $5581^s-1=q(q^4-1)(q^3+q^2-1)$, therefore $(5581^s-1)_2=q(q^4-1)(q^3+q^2-1)_2$. Again, if $q=2^a$, then $2^a=(5581^s-1)_2=4s_2$, therefore, $s_2=q/4$. Thus $q\ge 4$ and $q(q^4-1)(q^3+q^2-1)+1\ge 5581^{q/4}$. This inequality does not hold for $q>4$ and for $q=4$ the number $q(q^4-1)(q^3+q^2-1)+1$ is not a power of $5581$. Thus, we can assume that $q$ is odd. In this case, $(5581^s-1)_2=4s_2=(q^4-1)_2\ge 16$, therefore, again $s$ is even which yields a contradiction to Lemma~\ref{Nonsquares}.

Let $P(q)=q^8 + q^7-q^5-q^4-q^3+q+1$ and $R(q)=q^8-q^7+q^5-q^4+q^3-q+1$. If $t$ is even, then $r$ divides $(q^8-q^7+q^5-q^4+q^3-q+1, q^8+q^7-q^5-q^4-q^3+q)$, therefore $r=61$. Thus, $q^8-q^7+q^5-q^4+q^3-q+1=61^s$ for some $s$ and $61^s-1=q(q^4-1)(q^3-q^2+1)$, therefore $(61^s-1)_2=q(q^4-1)(q^3-q^2+1)_2$. If $q=2^a$, then $2^a=(61^s-1)_2=4s_2$, therefore, $s_2=q/4$. Thus $q\ge 4$ and $q(q^4-1)(q^3-q^2+1)+1\ge 61^{q/4}$. This inequality does not hold for $q \ge 32$, and for $q\in \{4,8, 16\}$ it is clear that the number $q(q^4-1)(q^3-q^2+1)+1$ is not a power of $61$. Thus, we can assume that $q$ is odd. In this case again $(61^s-1)_2=4s_2=(q^4-1)_2\ge 16$, therefore, $s$ is even which yields a contradiction to Lemma~\ref{Nonsquares}. If $t$ is odd, then $r$ divides $(q^8 + q^7-q^5-q^4-q^3+q+2, q^8-q^7+q^5-q^4+q^3-q+1)$, and we again obtain that $r \in \{47, 5581\}$. By Lemma~\ref{DND}, $r \not = 47$, therefore $r = 5581$. Again, we have $q^8-q^7+q^5-q^4+q^3-q+1=5581^s$ for some $s$ and $5581^s-1=q(q^4-1)(q^3-q^2+1)$, therefore $(5581^s-1)_2=q(q^4-1)(q^3-q^2+1)_2$. Again, if $q=2^a$, then $2^a=(5581^s-1)_2=4s_2$, therefore, $s_2=q/4$. Thus $q\ge 4$ and $q(q^4-1)(q^3-q^2+1)+1\ge 5581^{q/4}$. This inequality does not hold for $q>4$ and for $q=4$ the number $q(q^4-1)(q^3-q^2+1)+1$ is not a power of $5581$. Thus, we can assume that $q$ is odd. In this case, $(5581^s-1)_2=4s_2=(q^4-1)_2\ge 16$, therefore, again $s$ is even which yields a contradiction to Lemma~\ref{Nonsquares}.

Let $P(q)=q^8 + q^7-q^5-q^4-q^3+q+1$ and $R(q)=q^8-q^6+q^4-q^2+1$. If $t$ is even, then $r$ divides $(q^8-q^6+q^4-q^2+1, q^8 + q^7-q^5-q^4-q^3+q)$, therefore $r = 3$ which yields a contradiction to Lemma~\ref{DND}. If $t$ is odd, then $r$ divides $(q^8 + q^7 - q^5-q^4-q^3+q+2, q^8-q^6+q^4-q^2+1)$, therefore $r=41$. Thus, $q^8-q^6+q^4-q^2+1=41^s$ for some $s$ and $41^s-1=q^2(q^2-1)(q^4+1)$, therefore $(41^s-1)_2=q^2(q^2-1)(q^4+1)_2$. If $q=2^a$, then $2^{2a}=(41^s-1)_2=8s_2$, therefore, $s_2=q^2/8$. Thus $q\ge 4$ and $q^2(q^2-1)(q^4+1)+1\ge 41^{q^2/8}$. This inequality does not hold for $q > 4$, and for $q=4$ it is clear that the number $q(q^2-1)(q^4+1)+1$ is not a power of $41$. Thus, we can assume that $q$ is odd. In this case, $(41^s-1)_2=8s_2=(q^2-1)_2\cdot (q^4+1)_2\ge 16$, therefore, $s$ is even which yields a contradiction to Lemma~\ref{Nonsquares}.

Let $P(q)=q^8-q^6+q^4-q^2+1$ and $R(q)=q^8 + q^7-q^5-q^4-q^3+q+1$. If $t$ is even, then $r$ divides $(q^8-q^6+q^4-q^2, q^8 + q^7-q^5-q^4-q^3+q+1)=1$; a contradiction. If $t$ is odd, then $r$ divides $(q^8-q^6+q^4-q^2+2, q^8+q^7-q^5-q^4-q^3+q+1)$, therefore $r= 271$. As above, $q^8+q^7-q^5-q^4-q^3+q+1=271^s$ for some $s$ and $271^s-1=q(q^4-1)(q^3+q^2-1)$, therefore $(271^s-1)_2=q(q^4-1)(q^3+q^2-1)_2$. If $q=2^a$, then $2^a=(271^s-1)_2=2s_2$, therefore, $s_2=q/2$. Thus $q\ge 2$ and $q(q^4-1)(q^3+q^2-1)+1\ge 271^{q/2}$. This inequality does not hold for $q \ge 8$, and for $q\in \{2, 4\}$ it is clear that the number $q(q^4-1)(q^3+q^2-1)+1$ is not a power of $271$. Thus, we can assume that $q$ is odd. In this case, $(271^s-1)_2=2s_2=(q^4-1)_2\ge 16$, therefore, $s$ is even which yields a contradiction to Lemma~\ref{Nonsquares}.

Let $P(q)=q^8-q^6+q^4-q^2+1$ and $R(q)=q^8-q^7+q^5-q^4+q^3-q+1$. If $t$ is even, then $r$ divides $(q^8-q^6+q^4-q^2, q^8-q^7+q^5-q^4+q^3-q+1)=1$; a contradiction. If $t$ is odd, then $r$ divides $(q^8-q^6+q^4-q^2+2, q^8-q^7+q^5-q^4+q^3-q+1)$, therefore $r= 271$. Thus, $q^8-q^7+q^5-q^4+q^3-q+1=271^s$ for some $s$ and $271^s-1=q(q^4-1)(q^3-q^2+1)$, therefore $(271^s-1)_2=q(q^4-1)(q^3-q^2+1)_2$. If $q=2^a$, then $2^a=(271^s-1)_2=2s_2$, therefore, $s_2=q/2$. Thus $q\ge 2$ and $q(q^4-1)(q^3-q^2+1)+1\ge 271^{q/2}$. This inequality does not hold even for $q=2$. Thus, we can assume that $q$ is odd. In this case again $(271^s-1)_2=2s_2=(q^4-1)_2\ge 16$, therefore, $s$ is even which yields a contradiction to Lemma~\ref{Nonsquares}.

Let $P(q)=q^8-q^7+q^5-q^4+q^3-q+1$ and $R(q)=q^8-q^6+q^4-q^2+1$. If $t$ is even, then $r$ divides $(q^8-q^7+q^5-q^4+q^3-q, q^8-q^6+q^4-q^2+1)$, therefore $r=3$ which  yields a contradiction to Lemma \ref{DND}. If $t$ is odd, then $r$ divides $(q^8-q^7+q^5-q^4+q^3-q+2, q^8-q^6+q^4-q^2+1)$, therefore $r=41$. Thus, $q^8-q^6+q^4-q^2+1=41^s$, and we obtain a contradiction as above.

\smallskip

Let $S\cong {^2}G_2(q)$, where $q = 3^{2m+1} > 3$, or $S\cong {^2}F_2(q)$, where $q = 2^{2m+1} > 2$. Suppose $K = F(H) \ne 1$. By Lemma~$\ref{GKTheorem}$, $K$ is nilpotent and $K = \prod_{p_i \in \pi_1(H)}O_{p_i}(H)$. 
Let $p_1$ be an arbitrary prime divisor of $|K|$. Set 
$$K_0 = \prod_{p_j \ne p_1, p_j \in \pi_1(H)}O_{p_j}(H) \times \Phi(O_{p_1}(H)) \trianglelefteq H.$$ It is clear that $\Gamma(H/K_0)$ is a subgraph of $\Gamma(H)$ and $\pi_i(H/K_0) = \pi_i(H)$ for each $i>1$. Moreover,  $K/K_0$ is an elementary abelian $p_1$-group, and by \cite[Lemma~1]{Staroletov} $\Gamma(H/K_0) = \Gamma((H/K_0) \rtimes H/K)$. Without loss of generality, we can assume that $H/K$ acts irreducibly on $K/K_0$. If $S \cong ^2G_2(q)$ and $p_1 = 3$ or $S \cong ^2F_4(q)$ and $p_1 = 2$, then by Lemma~\ref{ConGraph}, the graph $\Gamma(H/K_0)$ is connected, hence, $\Gamma(H)$ is connected; a contradiction. If $p_1\not=3$ for $S \cong ^2G_2(q)$ and $p_1\not =2$ for $S \cong ^2F_4(q)$, then Lemma~\ref{SmGrAct} yelds $s(H) <3$; a contradiction. We have $K = 1$, and therefore $H$ is almost simple and $\Gamma(H)$ is a union of cliques. Finite almost simple groups with Gruenberg--Kegel graphs all of whose connected components are cliques are listed in the main result of~\cite{ZK} and there are no groups with such socles as in the case under consideration in that list.

\smallskip

Let $S$ be one of the following groups: $^2A_{5}(2)$, $E_{7}(2)$, $E_{7}(3)$, $M_{11}$, $M_{23}$, $M_{24}$, $J_{3}$, $HiS$, $Suz$, $Co_2$, $Fi_{23}$, $F_{3}$, $A_{2}(4)$, $^2E_6(2)$, $M_{22}$, $J_{1}$, $O'N$, $LyS$, $Fi'_{24}$, $F_{1}$, $J_{4}$. Then for each $i>1$ we have $|p_i(S)|=1$. Thus, $\pi_j(S)=\{p\}$ for some $j$, and we consider candidates for $p$ that satisfy the condition $p \equiv 1 \pmod 4$. Now it is easy to verify that $\pi(S)$ is not contained in $\pi(PSL_2(p))$ for all such $p$. \hfill $\Box$

\section{Proof of MAIN THEOREM}

Let $L$ be a simple group with $s(L)\ge 3$ and $H$ be a group such that $|H|=|L|$ and $\Gamma(H)=\Gamma(L)$. We claim that $H \cong L$. 

If $L\cong A_5\cong PSL_2(4)\cong PSL_2(5)$ or $L\cong A_6 \cong PSL_2(9)$, then by~\cite{KonKhr10} we have $H\cong A_6$ or $H/O_2(H)\cong A_5$. Since $|A_6|_3\not =|A_5|_3$, we have $H \cong L$. 

Let $L$ be one of the groups $A_7$, $PSL_2(49)$ or $PSU_4(3)$. Then their Gruenberg--Kegel graphs pairwise coinside. Moreover, by~\cite[Prop.~4]{MaslovaNechitailo26}, $H$ is one of the following groups: $A_7$, $PSL_2(49)$, $PSU_4(3)$, $PSL_2(49).2_3$ or $PSL_3(4).2_1$. We have $|A_7|=2^3\cdot 3^2\cdot 5\cdot 7$, $|PSL_2(49)|=2^4\cdot 3\cdot 5^2\cdot 7$, $|PSU_4(3)|=2^7\cdot 3^6\cdot 5\cdot 7$, $|PSL_2(49).2_3|=2^5\cdot 3\cdot 5^2\cdot 7$ and $|PSL_3(4).2_1|=2^7\cdot 3^2\cdot 5\cdot 7$. It easy to see that these groups have pairwise distinct orders, therefore $H\cong L$.

Let $L \cong A_n$, where $n\ge 11$ and both $n$ and $n-2$ are primes. By~\cite[Theorems~1 and~3]{Staroletov17}, $L$ is quasirecognizable by Gruenberg--Kegel graph, therefore $H\cong L$.

Let $L \cong PSL_2(q)$, where $q=p^l$. If $p$ is even, then $\pi_1(L)=\{2\}$ and by Lemma~\ref{GKTheorem}, $H/O_2(H)$ has a unique nonabelian composition factor $S$ such that $\pi_1(S)=\{2\}$. Moreover, for each $i>1$ there is $j>1$ such that $\pi_i(L)=\pi_j(S)$. Thus, $s(S)=3$, $\Gamma(S)=\Gamma(L)$, and by~\cite{AleksKondr}, either $S\cong A_6$, or either $S\cong PSL_2(p)$, where $p=2^t-1$ is a Mersenne prime, or $S\cong PSL_2(2^t)$. The case $S\cong A_6$ was considered above. If $S\cong PSL_2(p)$, then by~\cite[Theorem~3.1]{Khosravi}, $p=7$ and $q=8$. It is clear that $|PSL_2(7)|_3\not = |PSL_2(8)|_3$. If $S\cong PSL_2(2^t)$, then $t=l$ by Lemma~\ref{Zhigmondy}, therefore $H\cong L$.   

Let $q=p$ be odd. If $p=7$, then by~\cite[Theorem~3.1]{Khosravi}, $H$ has a unique nonabelian compositional factor $S$ and if $S\not \cong L$, then $H/O_2(H) \cong PSL_2(8)$, and we receive a contradiction as above. If $p=11$, then by~\cite{Hagie}, we have $H\cong L$ or $H\cong M_{11}$, and it is clear that $|M_{11}|\not =|PSL_2(11)|$, therefore both groups $M_{11}$ and $PSL_2(11)$ are uniquelly determined by order and Gruenberg--Kegel graph. If $11<p\equiv 3\pmod{4}$, then by~\cite[Theorem~3.1]{Khosravi} we have $H \cong L$. If $p=13$, then by Theorem~1, $H$ has a unique nonabelian compositional factor $S$ and either $S\cong L$ or $S\cong {^2}G_2(3)$. But $|{^2}G_2(3)|>|L|$, therefore, $H\cong L$. If $17<p\equiv 1\pmod{4}$, then by Theorem~1, $L$ is quasirecognizable by Gruenberg--Kegel graph, therefore $H\cong L$.

Let $q=p^2$, be odd. The cases $L\cong PSL_2(4)\cong A_5$, $L\cong PSL_2(9)\cong A_6$, and $L\cong PSL_2(49)$ were considered above. If $p \not \in \{2,3,7\}$, then by~\cite{KhosraviAB}, $L$ is quasirecognizable by Gruenberg--Kegel graph, therefore $H\cong L$. If $q=p^l$, where $l>2$, and $p$ is odd, then $L$ is quasirecognizable by Gruenberg--Kegel graph by~\cite{KhosraviB}, therefore $H\cong L$. 

Let $L\cong P\Omega_{2p'}^-(3)$, where $p'=2^m+1\ge 3$. The case $P\Omega_{6}^-(3) \cong PSU_4(3)$ was considered above. If $p'\ge 5$, then $L$ is quasirecognizable by Gruenberg--Kegel graph by~\cite{BabaiKhosravi}, therefore $H\cong L$.  

Let $L \cong G_2(q)$, where $q=3^l$. If $l>1$, then $L$ is quasirecognizable by Gruenberg--Kegel graph by~\cite{ZSS}, therefore $H\cong L$.  If $q=3$, then $\Gamma(L)=\Gamma(PSL_2(13))$, and then by Theorem~1, $H$ has a unique nonabelian compositional factor $S$ and if $S\not \cong L$, then $S\cong PSL_2(13)$. Moreover, in this case by Lemma~\ref{GKTheorem} $H/F(H)$, where $F(H)=O_2(H)\times O_3(H)$, is $PSL_2(13)$ or $PGL_2(13)$. Note that in $\Gamma(PGL_2(13))$, vertices $2$ and $7$ are adjacent, therefore, $H/F(H)\cong PSL_2(13)$. Consider a subgroup $$N = O_2(H) \times \Phi(O_3(H)).$$ Note that $N$ is a normal subgroup of $H$ and if $O_3(H)\not =1$, then $F(H)/N$ is an elementary abelian $3$-group, and without loss of generality we can assume that $H/F(H)$ acts absolutely irreducible on $F(H)/N$. Moreover, we have $\Gamma(H/N)$ is a subgraph of $\Gamma(H)$. Using Lemma~\ref{Brauer} and GAP~\cite{GAP} we obtain a contradiction. Thus, $F(H)=O_2(H)$. Now we have $|G_2(3)|=2^6\cdot 3^6\cdot 7 \cdot 13$ and $|H|=2^{t}\cdot |PSL_2(13)|$ for some $t$, where $|PSL_2(13)|=2^2\cdot 3\cdot 7\cdot 13$; a contradiction. Thus, $H \cong L$. 

If $L$ is one of the groups ${^2}G_2(q)$, ${^2}F_4(q)$ or $F_4(q)$, then $H \cong L$ by~\cite[Theorem~4.2]{MPS}. 

If $L\cong E_8(q)$, then $H \cong L$ by~\cite[Cor.~6.4]{MPS}.

By~\cite{Hagie}, the groups $J_1$, $M_{22}$, $M_{23}$, $M_{24}$, and $Co_2$ are recognizable by Gruenberg--Kegel graph, the groups $J_3$, $J_4$, $Suz$, $O'N$, $Ly$, $Fi_{23}$, $Fi_{24}'$, $M$, $B$, $Th$ are quasirecognizable by Gruenberg--Kegel graph, therefore in these cases, $H \cong L$.

By~\cite[Theorem~2]{Kon2020}, if $L$ is $HiS$ or $PSU_6(2)$, then $H$ is $HiS$ or $PSU_6(2)$. Moreover, $|HiS|=  2^9\cdot 3^2\cdot 5^3\cdot 7 \cdot 11$ and $|PSU_6(2)|=2^{15}\cdot 3^6\cdot 5\cdot 7\cdot 11$, therefore in this case, $H \cong L$.

By~\cite{Kon2015}, the groups $E_7(2)$ and $E_7(3)$ are recognizable by Gruenberg--Kegel graph.

By~\cite{Kon2021}, the group ${^2}E_6(2)$ is recognizable by Gruenberg--Kegel graph.
	
By~\cite[Theorem~9]{KonKhr12}, the group $PSL_3(4)$ is recognizable by Gruenberg--Kegel graph. \hfill $\Box$

\section{ACKNOWLEDGMENTS}

The author thanks her research advisor Natalia~V.~Maslova for problem statement and attention to the investigation.

\renewcommand{\refname}{References}

\end{document}